\documentclass[a4paper,11pt]{article}

\usepackage{amsmath, latexsym, amssymb, amsthm, graphicx,geometry, color,bbm}

\usepackage{hyperref}
\usepackage{esint}
\usepackage{xcolor}

\newcommand{\eps}{\varepsilon}

\newcommand{\R}{{\mathbb R}}

\newcommand{\Z}{{\mathbb Z}}
\newcommand{\N}{{\mathbb N}}

\newcommand{\boC}{{\mathcal{C}}}
\newcommand{\boD}{{\mathcal{D}}}
\newcommand{\boV}{{\mathcal{V}}}

\newcommand{\boF}{{\mathcal{F}}}
\newcommand{\boL}{{\mathcal{L}}}
\newcommand{\boM}{{\mathcal{M}}}
\newcommand{\boH}{{\mathcal{H}}}
\newcommand{\boR}{{\mathcal{R}}}
\newcommand{\boT}{{\mathcal{T}}}

\def\rest{\hskip 1pt{\hbox to 10.8pt{\hfill
\vrule height 7pt width 0.4pt depth 0pt\hbox{\vrule height 0.4pt
width 7.6pt depth 0pt}\hfill}}}

\theoremstyle{plain}
\newtheorem{thm}{Theorem}
\newtheorem{prop}{Proposition}
\newtheorem{lem}{Lemma}
\newtheorem{cor}{Corollary}
\newtheorem{defi}{Definition}

\theoremstyle{remark}
\newtheorem{rem}{Remark}

\title{On the binormal curvature flow for infinite Lipschitz curves}

\author{V. Banica, R.L. Jerrard, and D. Smets}

\begin{document}
\date\today
\maketitle

\begin{abstract}
This work establishes existence and weak-strong uniqueness results for the binormal
curvature flow of unbounded curves in $\R^3.$ The initial data can be arbitrary
Lipschitz curves with finite renormalized length, a class which contains 
important self-similar solutions.  
\end{abstract}

\section{Introduction}
We are interested in the binormal curvature flow equation
\begin{equation}\label{eq:main}
	\partial_t \gamma = \partial_s \gamma \times \partial_{ss} \gamma
\end{equation}
for curves in $\R^3$, where $t$ denotes the time variable, $s$ is an arc-length
(preserved by the flow), and $\times$ refers to the standard vector product in
$\R^3$. This is a model for the motion of concentrated vortex filaments in ideal
fluids, first formally derived  from the incompressible Euler equations in the
early 20th century, see \cite{DaR, LeC}. 
The curve may be either closed or unbounded, reflecting the purely local
character of the approximation whereby the geometric evolution \eqref{eq:main}
is derived from the Euler equations, and both cases have been considered from
the earliest works\footnote{For example, in \cite{DaR}: "Imaginiamo, nel liquido
indefinito, la presenza d'un solo tubo vorticoso di sezione trasversale cosl
piccola da poterlo assimilare ad una linea $L$, che sar\`a 
chiusa od estesa indefinitamente." (Let us imagine, within an infinite fluid,
the presence of a single vortex tube with a cross-section so small that it can
be treated as a line $L$, which may either be closed or extend indefinitely.)}
on the topic. No rigorous 
general construction of solutions of the 3d Euler equations with thin vortex
filaments evolving to leading order by \eqref{eq:main} has been given as of this
writing\footnote{This is however likely to be well within reach for LLMs at or
close to the frontier. At this moment in history, human assistance could still
no doubt be useful. We have not attempted anything in this direction.}, but a
conditional proof \cite{JeSeis} rigorously derives the binormal curvature flow
under a hypothesis that vorticity remains concentrated, on the smallest scale
permitted by the total energy, near some evolving curve in a weak regularity
class.

The binormal curvature flow also formally describes vortex filaments in quantum
fluids as modelled by the Gross-Pitaevskii equation. This has been predicted in
the physics literature since at least the early 90s \cite{PismenRubinstein} and
a rigorous construction of solutions with closed vortex filaments evolving via
\eqref{eq:main} has been given very recently, see \cite{dPJMW}. Both
\cite{dPJMW, JeSeis} address closed rather than unbounded vortex filaments. 

In addition, the binormal curvature flow is interesting purely as a geometric
evolution equation -- it may be characterized as a canonical Schr\"odinger
evolution for curves --  and for its rich structure, see for example
\cite{FadeevTak, LaPe}.

Some years ago, the second and third authors introduced a notion of weak
solution of the binormal curvature flow for closed curves, or more precisely for
finite mass integral 1-currents with no boundary, see  \cite{JeSm}. This
formulation is flexible enough to handle flows with change of topology or low
regularity, both seen in vortex filaments in physical fluids. It also plays a
crucial role in the above-mentioned conditional derivation of the binormal
curvature flow from the Euler equations. The restriction to closed curves/finite
mass, however, excludes many known interesting examples of rough solutions of
the binormal curvature flow for unbounded curves. These include self-similar
solutions that form a corner at time $t=0$ \cite{GRV}, 
more general solutions whose initial data has a single corner \cite{BaVe2}, and
solutions whose initial data is a polygonal curve with infinitely many corners
\cite{BaVe3}. Some of these solutions exhibit remarkable behaviour, 
including multifractality and intermittency \cite{BaEtAl}, with possible
implications for fluid turbulence.

Our first goal in this paper is to extend the notion of weak solutions to the
case of curves extending towards infinity. The definition of \cite{JeSm} relied
in an essential way on finiteness of mass, and a main point is to find a
reasonable replacement for this hypothesis, allowing for suitable unbounded
curves. We introduce the relevant notion of finite {\em renormalized length} for
a curve $\gamma\in {\rm Lip}(\R,\R^3)$ in Definition \ref{def:lren} below, and it
allows us to formulate in Definition \ref{def:weakbf} a definition of a weak
binormal curvature flow into which we build a compatible notion of finite {\em
renormalized mass}. With this in hand we are able easily to establish global
existence of weak solutions for initial data given by a Lipschitz curve of finite
renormalized length. One does not expect uniqueness in this generality. For
example, weak solutions can certainly experience self-intersections, and this
naturally gives rise to non-uniqueness. One may however hope for a weak-strong
uniqueness result, to give confidence that the notion of solution is not so weak
as to introduce {\em spurious} non-uniqueness.
Our second and main goal is to prove exactly such a result in our new framework.

\medskip

Our starting point is the 
following variant of an identity first observed in \cite{Je1}:  
\begin{lem}\label{lem:weakformsmooth}
Let $\gamma(t,s)$ be a smooth solution of \eqref{eq:main} 
on $I \times \R$, where $I$ is an open time interval and $s \in \R$ is
an arc-length. Assume moreover that
$|\gamma(t,s)| \to \infty$ as $|s| \to \infty$, uniformly for $t \in I$. 
Then for every vector field $X\in \mathcal{D}(\R^3,\R^3)$ and every $t\in I$, 
\begin{equation}
\label{eq:key}
\frac{d}{dt} \int_{\R} X(\gamma(t,s)) \cdot \partial_s\gamma(t,s)\, ds 
= -\int_{\R} D\left( {\rm curl} X\right)(\gamma(t,s)) : \left(
\partial_s\gamma(t,s) \otimes \partial_s\gamma(t,s)\right)
\, ds.
\end{equation} 
\end{lem}
\noindent If we denote by $\Gamma_t \subset \R^3$ the image of the curve
$\gamma(t,\cdot),$ and momentarily assume for simplicity that $\gamma(t,\cdot)$ is 
injective for fixed $t$, then the geometric content of \eqref{eq:key} may 
be made more apparent by rewriting it as 
\begin{equation}
\label{eq:keybis}
\frac{d}{dt} \int_{\Gamma_t} X \cdot \tau_t \, d\boH^1  
= -\int_{\Gamma_t} D\left( {\rm curl} X\right): \left( \tau_t \otimes
\tau_t\right)\, d\boH^1,
\end{equation} 
where $\tau_t : \Gamma_t \to \R^3$ is the oriented unit tangent vector field to
$\Gamma_t$, and $d\boH^1$ refers to the one-dimensional Hausdorff measure. 
Contrary to
\eqref{eq:main}, Equation \eqref{eq:keybis} only involves first order
derivatives of the curves. It also shows that while orientation is important, 
parametrization is much less.

\medskip

The space $\boD_1(\R^3)$ of 
one-dimensional currents in the sense of Federer and Fleming is 
isomorphic to the space $\boD'(\R^3,\R^3)$ of vector-valued distributions.
Using this identification, a $1$-current $T \in \boD'(\R^3,\R^3)$ is said to be:
\begin{itemize}
\item {\it Locally integer rectifiable}    
if it can be expressed as
$$
T(X) = \int_M X \cdot \tau \, \theta d\boH^1, \qquad \forall X \in
\boD(\R^3, \R^3),
$$
where $M$ (its {\it geometric support}) is an $\boH^1$-measurable 
countably 1-rectifiable subset of
$\R^3$, $\tau : M \to \R^3$ (its {\it orientation}) is $\boH^1$-measurable 
and equal for $\boH^1$ a.e. $x \in M$ to a unit vector in the tangent 
space $T_xM$, and $\theta$ (its {\it multiplicity}) is a locally 
$\boH^1$-integrable positive integer-valued function.
\item {\it Without boundary} if
$$
\partial T (\phi) := T(\nabla \phi) = 0, \qquad \forall \phi \in \boD(\R^3,\R).
$$
\end{itemize}
In the sequel we denote by 
$$
\boT := \left\{ T \in \boR_1^{\rm loc}(\R^3) \text{ s.t. } \partial T = 0
\right\}
$$
the set of locally integer rectifiable one-dimensional currents in $\R^3$ without
boundary.
To an arbitrary Lipschitz curve $\gamma \in {\rm Lip}(\R,\R^3)$ parametrized 
by arc-length and such that $|\gamma(s)|\to \infty$ as $|s| \to \infty$, we 
may associate the one dimensional current $T[\gamma]$
defined by
$$
T[\gamma](X) := \int_\R X(\gamma(s))\cdot \gamma'(s)\, ds, \qquad \forall X \in
\boD(\R^3,\R^3),
$$
and it can be verified that $T[\gamma] \in \boT.$ The set $\boT$ inherits the topology 
of distributions, and because of its important closeness and compactness
properties (to be recalled later in Section \ref{sect:compactness}), it is a 
natural candidate space for weak
solutions of \eqref{eq:main}. 

Because the right-hand side of \eqref{eq:keybis} involves quadratic expressions 
in the tangent vector, weak limits of smooth binormal curvature flows may under
certain circumstances (see \cite{JeSm}) exhibit defect measures due to oscillations 
of the tangent directions. For this reason, we shall also consider the  
space $\boV := \boM(\R^3 \times S^2)$ of Radon measures on $\R^3 \times S^2$, 
and for an arbitrary curve $\gamma$ as above, the measure $V[\gamma] \in \boV$ given by
$$
V[\gamma](\varphi) := \int_\R \varphi(\gamma(s), \gamma'(s))\, ds, \qquad
\forall \varphi \in \boC_c(\R^3\times S^2,\R).
$$
For $T \in \boT$ and for $V \in \boV$, we define the Radon measures $\|T\|$ 
and $\|V\| \in \boM(\R^3)$ by 
$$
\|T\|(U) := \sup \left\{T(X), \ X \in \boD(U,\R^3), \|X\|_\infty \leq 1\right\},
$$
and $\|V\|(U) := V(U \times S^2)$, for each open bounded subset $U \subset \R^3.$
We shall call them the {\it mass} (of $T$ and $V$ respectively) and stress that, 
in the context of interest to us here, these will {\it not} in general be a 
finite measures.

In view of \eqref{eq:keybis}, we first define a notion of 
{\it generalized} solutions.

\begin{defi}\label{eq:gensolu}
Let $I \subset \R$ be an interval. A family $(V_t)_{t \in I}$ of Radon 
measures on $\R^3 \times S^2$ is called a generalized 
binormal curvature flow on $I$ if
\begin{enumerate}
\item $\forall \mathcal{O} \subset \R^3 \times S^2$ open bounded, the map
$t \mapsto V_t(\mathcal{O})$ is bounded measurable on $I$.
\item $\forall X \in \mathcal{D}(\R^3,\R^3)$ the map $t \mapsto V_t(X \cdot
\xi)$ is Lipschitz on $I$ and satisfies
\begin{equation}\label{eq:weakvari}
\frac{d}{dt} \iint  X \cdot \xi \, dV_t  = 
- \iint D({\rm curl}(X))\, : \,
\xi\otimes\xi\: dV_t,
\end{equation}
for a.e $t \in I.$
\end{enumerate}
\end{defi}
Equation \eqref{eq:weakvari} only involves the first and
second moments of $V_t$ with respect to the variable $\xi$, in particular
there is no hope of uniqueness of such solutions, and no well defined
notion of initial data either. Besides, such measures may be diffuse and 
thus far from the original notion of curve. On the other hand, a main advantage 
of such a notion is that it is linear in $V_t$ and therefore stable under 
weak forms of convergence, provided some uniform local mass bounds may be
derived.

The uniform control of local mass seems critical for a good notion of
weak solutions, and probably implies some limitation on the initial data even
in the class $\boT$. As a matter of fact, there are initial data 
$T_0 \in \boT$ which exhibit infinite mass concentration 
(and even leave the space of distributions) in finite time. 
An example of such a behavior can be obtained e.g. by  
considering $T_0 = \sum_{n \geq 1} T[C_n]$ where the $C_n$ are circles of
radii $r_n$, perpendicular to the xy-plane and initially centered on the z-axis at the
points $(0,0,\frac{1}{r_n})$, oriented so that they travel downward, and with the 
condition that $r_n \to 0$ as $n \to \infty$ but $\sum_{n \geq 1} r_n = \infty.$ 
At time $t=1^-$ all these circles have flown back to the origin, thus  
failing to satisfy locally finite mass condition. One can construct more
complicated examples in the same spirit that exhibit infinite mass concentration
near the origin on a dense set of times. 
These examples suggest that some restriction 
on the behavior of the initial data at infinity is necessary. In the
sequel we focus our attention on Lipschitz curves with  
finite {\it renormalized} length, as defined below.

\begin{defi}\label{def:lren}
Let $\gamma \in {\rm Lip}(\R, \R^3)$ be parametrized by
arc-length, and such that $|\gamma(s)| \to +\infty$ as $|s| \to +\infty.$ 
The renormalized length of $\gamma$ is defined by
$$
\boL_{ren}(\gamma) := \lim_{R \to +\infty} M(\gamma, R) - 2R,
$$
where $M(\gamma, R) := |\{ s \in \R \text{ s.t. } |\gamma(s)| < R\}| =
\|V[\gamma]\|(B_R)$ is the length of $\gamma$ within $B_R.$ 
The limit above always exists\footnote{See Proposition \ref{Lrenbis}.} in $\R
\cup \{+\infty\}.$
\end{defi}

\begin{rem}
It can be verified from their asymptotic expansions that the self-similar 
solutions considered in \cite{GRV} have finite renormalized length, it is 
actually equal to $0$, and preserved in time across the singularity. Similarly,
the rough unbounded solutions in \cite{BaVe2, BaVe3, BaEtAl} all have finite
renormalized length.
\end{rem}

\begin{rem}
For $v\in \R^3$, the translated curve $\gamma_v(s) :=\gamma(s)+v$ 
has a finite renormalized arc-length if and only if $\gamma$ does, but
$\boL_{ren}(\gamma_v)$ may depend on $v$.     
\end{rem}

We are now in position to present our extension of the notion of weak 
solutions for such initial data.

\begin{defi}\label{def:weakbf} Let $\gamma$ be a Lipschitz curve with finite
renormalized length and let $I \subseteq \R$ be an open
interval such that $0 \in I.$ A continuous family $(T_t)_{t\in I}$ in $\boT$ is
called a weak binormal curvature flow with initial datum $T_0 = T[\gamma] \in \boT$ 
if there exists generalized solution $(V_t)_{t \in I}$ in $\boV$ such that
\begin{itemize}
\item For all $t \in I$ and $X \in \boD(\R^3,\R^3)$, 
\begin{equation}\label{eq:def1i}
T_t(X) = \iint X \cdot \xi \, dV_t.
\end{equation}
\item
The following uniform mass bounds holds : 
\begin{equation}\label{eq:def1iii}
\limsup_{R \to \infty} \sup_{t \in I} \Big( \|V_t\|(B_R) - 2R \Big) \leq
\boL_{ren}(\gamma).
\end{equation}
\end{itemize}
\end{defi}

Condition \eqref{eq:def1i} is a compatibility condition of $V_t$ relative to $T_t$;
it states that the first moment of $V_t$ with respect to 
the angular variable $\xi \in S^2$ coincides with $T_t$.
Condition \eqref{eq:def1iii} can be viewed as a weak form  
replacement of the preservation of arc-length for the classical solutions of 
\eqref{eq:main}. It requires in particular that an excess of mass compared 
to the initial datum cannot flow from infinity towards bounded sets. This will play
a key role regarding both global existence and weak-strong uniqueness. 

\medskip
We shall prove :

\begin{thm}\label{thm:existence} 
Let $\gamma_0$ be a Lipschitz curve with finite renormalized length. Then there
exists a global weak binormal curvature flow $(T_t)_{t\in \R}$ with initial
datum $T_0 = T[\gamma_0].$
\end{thm}

The weak solutions we construct are obtained as limits of smooth solutions.
These may not be unique, and they actually shouldn't in case of
self-intersections. However, we will prove

\begin{thm}\label{thm:wsuniqueness}
Let $I \subseteq \R$ be an open interval such that $0 \in I$ and
let $\gamma : I \times \R \to \R^3$ be a classical solution of 
\eqref{eq:main} 
such that 
\begin{itemize}
\item $\boL_{ren}(\gamma(0,\cdot)) < +\infty,$
\item $\partial_{ss}\gamma \in \boC(I, H^2(\R))$,
\item $\forall t \in I$, $\gamma(t,\cdot)$ is without self-intersection.
\end{itemize}
Then $T_t := T[\gamma(t,\cdot)]$ is the unique weak solution on 
$I$ with initial datum $T[\gamma(0,\cdot)]$. 
\end{thm}
\medskip

\begin{rem}
Related notions of {\em renormalized length} have appeared before in more
specialized situations. The earliest example of which we are aware is a paper of
Langer and Perline \cite{LaPe}, who define a renormalized length for
asymptotically linear curves, that is, $\gamma:\R\to\R^3$ such that $se_3 -
\gamma(s) \to \gamma_\pm e_3$ as $s\to \pm\infty$. It follows easily from
Proposition \ref{modulustomass} that their renormalized length is a special case
of our Definition \ref{def:lren}. Our class of curves of finite renormalized
length is larger in that it allows different asymptotic directions as $s\to
\pm\infty$ and does not require pointwise convergence to a shifted ray. 
    
Langer and Perline introduce their renormalized length as a Hamiltonian that
generates the binormal curvature flow, with respect to a natural Poisson
structure on the space of asymptotically linear curves, extending similar
earlier results for closed curves.
\end{rem}

\begin{rem}
The proof of Theorem \ref{thm:wsuniqueness} relies, as in \cite{JeSm}, on
estimating a quantity $K(t)$ that controls a kind of discrepancy at time $t$
between the weak and strong solutions. In particular we prove that if $K(0)=0$,
then $K(t)$ vanishes for all $t\in I$, and thus the weak and strong solution
coincide.
    
Our proof also yields estimates of the growth of $K(t)$, if $K(0)$ is nonzero.
Since $K(t)$ measures a sort of geometric distance between the smooth curve and
the weak solution, the estimates in the proof of Theorem \ref{thm:wsuniqueness}
yield some control of the instability of merely Lipschitz perturbations of a
smooth curve. We do not elaborate on this here, but see \cite{JeSm} for a
discussion of these issues in the setting of closed curves.
\end{rem}

\begin{rem} 
It is tempting to extend Definition \ref{def:weakbf} to arbitrary initial
data $T_0 \in \boT$ replacing \eqref{eq:def1iii} by
\begin{equation}\label{eq:forcur}
\limsup_{R \to \infty} \big( \|V_t\|(B_R) - \|T_0\|(B_R) \big) \leq
0.
\end{equation}
Both definitions agree for initial Lipschitz curves that do not 
go back over themselves (i.e. if $\|T[\gamma]\| = \|V[\gamma]\|).$
To prove an existence theorem in that broader framework, one might 
look for a suitable decomposition theorem for currents in $\boT$ into e.g., 
cycles and unbounded curves, but the latter cannot certainly be required
to have finite renormalized length, and control over local mass will remain
a necessary step.
\end{rem}

\section{Lipschitz curves with finite renormalized length}

In this section we provide some properties of the renormalized length as well as
some alternative equivalent definitions of curves with finite
renormalized length. 

Our first Proposition below shows in particular, and this is necessary for 
$\boL_{ren}$ to make sense, that the limit appearing in 
Definition \ref{def:lren} always exists in 
$\R \cup \{+\infty\}$. Recall the notation
$$
M(\gamma,R) := |\left\{ s \in \R \text{ s.t. } |\gamma(s)| < R\right\}|
$$
for the mass of the curve $\gamma$ inside the open ball $B_R.$

\begin{prop}\label{Lrenbis}
Let $\gamma \in {\rm Lip}(\R, \R^3)$ be parametrized by arc-length and such 
that $|\gamma(s)| \to +\infty$ as $|s| \to +\infty$. Let $s_0 \in \R$ be such 
that $|\gamma(s_0)|=\min_{s\in\mathbb R}|\gamma(s)|=:R_0$.
Then  $M(\gamma,R)-2R$ is an increasing function of $R\in [R_0,\infty)$. If
moreover its limit is finite, i.e. if $\mathcal L_{ren}(\gamma)<\infty$, then 
for all $R >0$
\begin{equation}\label{M-Rbound}
M(\gamma,R) \leq \max(0,2R + \mathcal L_{ren}(\gamma)),
\end{equation}
the following limits exist	
\begin{equation}\label{limMpm}
\boL_{ren}^\pm(\gamma):=\lim_{R \to +\infty} M^\pm(\gamma, R) - R,
\end{equation}
where
$$M^\pm(\gamma, R):=|\{\pm(s-s_0)\geq 0, |\gamma(s)|< R\}|,$$	
and
\begin{equation}\label{modlim}
\lim_{s \to \pm\infty} |s|-|\gamma(s)|=\mathcal L_{ren}^\pm\pm s_0.
\end{equation}
\end{prop}

\begin{proof}
We first note that $M^\pm(\gamma,R)$ and $M(\gamma,R)$ vanish 
for $R\in [0,R_0]$. 
Let then $R_0 \leq R_1 < R_2$ be given, and define 
$$s_1 = \max \{ s\geq s_0 \text{ s.t. } |\gamma(s)| \leq R_1\},
\text{ and }
s_2 = \min \{ s\geq s_1 \text{ s.t. } |\gamma(s)| \geq R_2\}.$$
By construction $R_1 < |\gamma(s)| < R_2$ for all $s \in (s_1, s_2)$,  
and therefore $M^+(\gamma, R_2) \geq M^+(\gamma, R_1) + (s_2 - s_1).$ 
On the other hand since $\gamma$ is parametrized par arc-length 
and since $|\gamma(s_2) - \gamma(s_1)| \geq R_2 - R_1$, we have $s_2 - s_1 \geq
R_2 - R_1$. Combining both inequalities it follows that
$$
M^+(\gamma, R_2) - R_2 \geq M^+(\gamma, R_1) - R_1.  
$$
The case of $M^-$ is perfectly similar, and therefore we deduce 
that $M^\pm(\gamma,R)-R$ are increasing function of $R\in [R_0,\infty)$, 
and so is their sum $M(\gamma,R)-2R$, which yields \eqref{M-Rbound} 
and the existence of the limits in \eqref{limMpm}.

We now prove \eqref{modlim} for the case $s \to +\infty$, the other case being
once more essentially identical. We define for $R\geq R_0$ the last visiting 
``time''
$$s^+(R) = \max \{ s \geq s_0 \text{ s.t. } |\gamma(s)| = R\}$$
and the set
$$
Ext(R) = \{ s \in [s_0, s^+(R)] \text{ s.t. } |\gamma(s)| \geq R\}.
$$
By construction we therefore have
\begin{equation}\label{eq:splus0}
M^+(\gamma, R) + |Ext(R)| =  s^+(R) - s_0.
\end{equation}
We next denote by $\tilde R\geq R$ the maximum reached by $|\gamma(s)|$ 
for $s\in [s_0, s^+(R)]$. Since $\gamma$ is parametrized by arc-length, 
we have (the factor two comes from the round trip between radii $R$ and $\tilde R$):
\begin{equation}\label{eq:splus1}
|Ext(R)| \geq 2 (\tilde R - R).
\end{equation}
For arbitrary $R' > \tilde R$, we also have
\begin{equation}\label{eq:splus2}
\begin{split}
M^+(\gamma, R') &= \big(s^+(R) - s_0\big) + |\{ s \geq s^+(R) \text{ s.t. }
|\gamma(s)| < R'\}|\\
&\geq \big(s^+(R) - s_0\big) + \big(R' - R),
\end{split}
\end{equation}
where we have used once more that $\gamma$ is arc-length parametrized for the
last inequality. Combining \eqref{eq:splus0} and \eqref{eq:splus2} we obtain
\begin{equation}\label{eq:splus3}
0 \leq |Ext(R)| \leq  \Big(M^+(\gamma, R') - R'\Big) - \Big(M^+(\gamma, R) - R\Big).
\end{equation}
Taking (e.g.) $R' = \tilde R + 1$ in the former, and letting $R \to +\infty$, it 
follows from \eqref{limMpm} and \eqref{eq:splus1} that
\begin{equation}\label{eq:splus4}
\lim_{R \to +\infty} (\tilde R - R) \leq \frac12 \lim_{R \to +\infty} |Ext(R)| = 0.
\end{equation}
Subtracting $R = |\gamma(s^+(R))|$ from both sides of \eqref{eq:splus0},
rearranging, and letting then $R \to +\infty$ yields
$$
\lim_{R \to +\infty} s^+(R) - |\gamma(s^+(R))| = \boL_{ren}^+ + s_0, 
$$
which corresponds to \eqref{modlim}, but only for values of $s$ of the form
$s^+(R).$ The mapping $R \mapsto s^+(R)$ is increasing by definition, and we
already know that it tends to infinity as $R \to +\infty$ (indeed $s^+(R) = R +
\boL_{ren}^+ + s_0 + o(1)$). It may not be continuous, and therefore its image
may have holes, but its jumps are given by the values $|Ext(R)|$ (countably many 
of which, at most, being positive), and the latter asymptotically vanish in view of 
\eqref{eq:splus4}. The conclusion \eqref{modlim} therefore follows, using one
last time the fact that $\gamma$ is arc-length parametrized.
\end{proof}

In Proposition \ref{Lrenbis} we have derived \eqref{modlim} as a consequence
of the finiteness of the renormalized length. In the following we show that the reverse 
implication also holds (and is actually simpler), providing therefore an 
equivalent definition.

\begin{prop}\label{modulustomass}
Let $\gamma \in {\rm Lip}(\R,\R^3)$ be a parametrized by arc-length. 
If we have the existence of the following limits:
$$
\gamma^\pm := \lim_{s \to \pm\infty} \left(s \mp  |\gamma(s)|\right),	
$$
then we also have the existence and values of the following limits:
$$
\lim_{R \to \pm\infty}|\{\pm s>0, |\gamma(s)|<R\}|-R=\gamma^\pm.
$$
In such case $\boL_{ren}(\gamma)<+\infty$, and we have
$$
\mathcal L_{ren}(\gamma)=\gamma^++\gamma^-.
$$	
\end{prop}
\begin{proof}
Let $\epsilon>0$ be arbitrary. By assumption there exists $s_\epsilon>0$ such that 
for all $s\geq s_\epsilon$ we have
$$
s-\gamma^+-\epsilon\leq |\gamma(s)|\leq s-\gamma^+ + \epsilon.
$$
Let $R_\epsilon := \max(|\gamma(s)|, s \in [-s_\epsilon,s_\epsilon]).$
On one hand, for all $R > \max(R_\eps, s_\eps - \gamma^+ -
\eps)$ we obtain
$$
|\{s\geq s_\epsilon \text{ s.t. } |\gamma(s)|<R\}|\leq |\{s\geq s_\epsilon
\text{ s.t. } s < R+\gamma^++\epsilon\}| = R + \gamma^++\epsilon-s_\epsilon,
$$
and therefore 
$$
|\{s\geq 0, |\gamma(s)|<R\}| - R \leq \gamma^+ + \epsilon.
$$
On the other hand, for the same range of $R$
$$
|\{s\geq s_\epsilon \text{ s.t. } |\gamma(s)|<R\}|\geq |\{s\geq s_\epsilon
\text{ s.t. } s < R+\gamma^+-\epsilon\}| = R + \gamma^+ - \epsilon-s_\epsilon,
$$
and therefore by definition of $R_\eps$
$$
|\{s\geq 0, |\gamma(s)|<R\}| - R \geq \gamma^+ - \epsilon.
$$
This establishes the existence of the claimed limit as $R \to +\infty$, 
and its value $\gamma^+$. The case $R \to -\infty$ is very similar, 
and the remaining formula for $\boL_{ren}$ then follows after subtraction 
of both.
\end{proof}

Although it is intuitive that a finite renormalized length is somehow related to 
a decay of the curvature at infinity, it doesn't translate in terms of 
standard functional spaces, in particular the ones for which it is handy to
construct a Cauchy theory of \eqref{eq:main}. Curves with finite renormalized 
length are sufficiently straight and have asymptotic directions at infinity, as 
described in the following:
\begin{lem}\label{lem:asymptodir}
When $\boL_{ren}(\gamma) < +\infty$, there exist $\gamma^\pm \in \R$
and $a^\pm \in S^2$ such that
$$
\lim_{s \to \pm \infty} s \mp |\gamma(s)| = \gamma^\pm \quad\text{ and } \quad
	\lim_{s \to \pm \infty} \frac{\gamma(s)}{|\gamma(s)|} = a^\pm.
$$
Moreover, $\boL_{ren}(\gamma) = \gamma^+ + \gamma^-.$
\end{lem}
\begin{proof}
The first part related to $\gamma^\pm$ as already been treated in the previous
two propositions. We therefore only concentrate on the existence of the
asymptotic directions $a^\pm$. Let $s_0$ and $R_0$ be defined as in the 
statement of Proposition \ref{Lrenbis}. 
Let us also denote by $O$ the origin in $\R^3$, and by $P_1 = \gamma(s_1)$ and
$P_2 = \gamma(s_2)$ two points on the curve with $s_0 < s_1 < s_2$ and $R_1 :=
|\gamma(s_1)| < R_2 := |\gamma(s_2)|.$ Finally denote by $\theta$ the magnitude of 
the angle between $OP_1$ and $OP_2$. Since $\gamma$ is parametrized
by arc-length, we have $s_1 - s_0 \geq R_1 - R_0$ and $s_2 - s_1 \geq
|P_2 - P_1|.$ Let $Q_1$ denote the orthogonal projection of $P_1$ on the line $OP_2$.
Then $|P_2 - P_1| \geq |P_2 - Q_1| = R_2 - R_1\cos(\theta).$  Combining the
previous inequalities, we obtain that
$$
s_2 - s_0 \geq R_2 + R_1(1-\cos(\theta)) - R_0,
$$
that is
$$
s_2 - |\gamma(s_2)| \geq R_1(1 - \cos(\theta)) + s_0 - R_0.
$$
Since $R_0$ is fixed, and since $s \mapsto s - |\gamma(s)|$ has a limit as $s \to
+\infty$ in view of \eqref{modlim}, we obtain that $\cos(\theta)$ must converge
to one when $R_1$ (and thus $R_2$) converge to $+\infty$. This provides the
existence of $a^+$. The one of $a^-$ follows similarly. 
\end{proof}

\section{Conservation of renormalized length for smooth flows}

Having a curvature $\partial_{ss}\gamma$ in $H^k(\R)$ for some $k\geq 0$ is probably 
the simplest setting for the study of a Cauchy theory for \eqref{eq:main}. 
Although such a condition is not  
sufficient per se for a curve to have finite renormalized length, 
it is strong enough to preserve it. More precisely, we have:

\begin{prop}\label{lem:lrenpreserve}
Let $\gamma$ be a classical solution of \eqref{eq:main} on $\R \times \R$, 
and assume that 
\begin{itemize}
\item $\boL_{ren}(\gamma_0) < + \infty,$
\item $t \mapsto \partial_{ss}\gamma(t, \cdot) \in \mathcal{C}(\R, H^1(\R,\R^3))$.
\end{itemize}
Then $\boL_{ren}(\gamma(t, \cdot)) = \boL_{ren}(\gamma_0)$, for all $t \in \R.$
\end{prop}
\begin{proof}
Let $T > 0$. In view of Proposition \ref{modulustomass}, it suffices to show that
$$
\exists \gamma^+(T):=\underset{s\rightarrow +\infty}{\lim}(s\mp |\gamma(T,s)|), 
$$
and that these values are identical to their counterparts at time zero. We have:
$$
|\gamma(T,s)|-|\gamma(0,s)| = 
\int_{0}^{T} \partial_t |\gamma(t,s)| \,dt
$$
$$= \int_{0}^{T} \partial_t \gamma(t,s)\cdot \frac{\gamma(t,s)}{|\gamma(t,s)|} \,dt
=\int_{0}^{T} \Big(\partial_s \gamma(t,s)\wedge
\partial_{ss}\gamma(t,s)\Big)\cdot \frac{\gamma(t,s)}{|\gamma(t,s)|} \,dt
$$
$$
=-\int_{0}^{T} \Big(\partial_s \gamma(t,s)\wedge
\frac{\gamma(t,s)}{|\gamma(t,s)|}\Big) \cdot \partial_{ss}\gamma(t,s) \,dt.
$$
In particular
$$
\big| |\gamma(T,s)|-|\gamma(0,s)| \big| \leq \int_{0}^{T}
|\partial_{ss}\gamma(t,s)| \,dt.
$$
To complete the argument, for arbitrary $\eps>0$ we shall 
prove the existence of $s_{\eps,T} > 0$ such
that for all $|s| \geq s_{\eps,T}$ 
$$
\left|\int_{0}^{T}|\partial_{ss}\gamma(t,s)|dt\right|\leq \eps.
$$
Suppose on the contrary that this does not hold. We would obtain sequences
$(s_n)_{n\in \N}$ with $|s_n|\to \infty$ and $(t_n)_{n\in \N}$ with 
$0 \leq t_n \leq T$ such that all $n \in \N$
$$
|\partial_{ss}\gamma(t_n, s_n)| > \frac{\eps}{T}.$$
Let $\tilde T\in[0, T]$ be a limit of a convergent subsequence 
$(t_{n_k})_{k \in \N}$. Since by assumption 
$\partial_{ss}\gamma\in\mathcal C([0,T], H^1(\mathbb R))$, using the Sobolev embedding of $H^1(\R)$ into $\mathcal{C}_0(\R)$ 
it follows that there exists $k_0$ such that for all $k\geq k_0$ we have
$$
\|\partial_{ss}\gamma(t_{n_k},\cdot)-\partial_{ss}\gamma(\tilde T,\cdot)\|_{L^\infty(\R)}
\leq \frac{\eps}{2T}.
$$
In particular, for all all $k\geq k_0$
$$
|\partial_{ss}\gamma(\tilde T, s_{n_k})| > \frac{\eps}{2T},
$$
which leads to a contradiction when letting $k$ to infinity by invoking
Sobolev embedding a second time.
\end{proof}

\section{Space and time compactness}\label{sect:compactness}

As a consequence of Federer and Fleming closedness/compactness theorem 
(see e.g. \cite{Fed} 4.2.17 or \cite{Sim} 27.3), if $(T_n)_{n\in \N}$ 
is a sequence in $\boT$ (in particular $\partial T_n = 0$) such that 
\begin{equation}\label{eq:equibounded}
\sup_{n \in \N} \|T_n\|(B_R) < +\infty \qquad \forall R > 0,
\end{equation}
then there exists $T \in \boT$ such that, up to a subsequence,  
$$T_n \to T \quad \text{in } \boD'(\R^3, \R^3) \quad \text{as } n \to \infty.$$

The topology of vector distributions, when restricted to 
subsets of $\boT$ verifying bounds such as \eqref{eq:equibounded}, is metrizable.
More precisely,  under assumption \eqref{eq:equibounded}
we have\footnote{See e.g. \cite{Sim} 31.2.}
$$
T_n \to T \in \boT \text{ in } \boD'(\R^3, \R^3) \qquad \text{iff} \qquad d_{\boF,
R}(T_n,T)\to 0 \text{ as } n \to \infty, \ \forall R > 0,
$$
where the localized flat pseudo-distance $d_{\boF,R}$ is defined by
$$
d_{\boF,R}(T_n,T) = \sup \left\{ T_n(X)-T(X),\ \|X\|_\infty \leq 1, \|{\rm
curl}(X)\|_\infty \leq 1,\ {\rm supp}(X) \subset B_R\right\}.
$$
Equivalently, convergence holds iff $d_{\boF}(T_n, T) \to 0$ as $n \to \infty$, 
for the distance 
$$
d_{\boF}(T, T') := \sum_{m = 1}^\infty 2^{-m} \frac{d_{\boF, m}(T,T')}{1 +
d_{\boF,m}(T, T')}, \qquad \forall T, T' \in \boT.
$$
This can be rephrased as :
\begin{prop}\label{prop:Zcompact}
Let $b : \R^+ \to \R^+$ be arbitrary. Then the subset
$$
Z \equiv Z_b := \left\{ T \in \boT \text{ s.t. } \|T\|(B_R) \leq b(R), \quad \forall R
> 0 \right\},
$$
equipped with the metric $d_{\boF}$, is a compact metric space. 
\end{prop}

We shall now derive continuity in time estimates for generalized weak binormal flows.
The undercurrent $T_V$ associated to a Radon measure $V \in \boV$ is defined as
its first moment
$$
T_V (X) := \int X(x) \cdot \xi \, dV(x,\xi) \qquad \forall X \in \boD(\R^3,\R^3).
$$
It is called without boundary if $T_V(\nabla \varphi) = 0$ for all $\varphi \in
\boD(\R,\R^3).$  We have : 

\begin{prop}\label{prop:estimee}
Let $(V_t)_{t\in I}$ be a generalized binormal curvature flow on $I$ and denote 
by $(T_{V_t})_{t\in I}$  its family of associated undercurrents, assumed to be
boundary free.\\  
There exists a universal constant $C>0$ such that $\forall t_1,t_2 \in I$ and $\forall 
X \in \boD(\R^3,\R^3),$  
$$
\Big| T_{V_{t_1}}(X) - T_{V_{t_2}}(X) \Big| \leq C \Big( \sup_{t\in I}
\|V_t\|(A)^\frac12 \Big)\,\|{\rm curl}(X)\|_\infty \, |t_1-t_2|^\frac12 ,
$$
where $A := \{ x \in \R^3 :  {\rm dist}(x, {\rm supp}(DX)) \leq |t_1-t_2|^\frac12 \}.$
\end{prop}

The proof combines equation \eqref{eq:weakvari}, the mass bounds, 
and interpolation. It is mostly contained in \cite{JeSm}, except for 
the infinite mass context, and since it is short we repeat the details
here for completeness.  

\noindent{\bf Proof.}
Let $\eps>0$ to be determined later, and let $\rho_\eps(x):=\eps^{-3}\rho(x/\eps)$, where $\rho(x)=\zeta(|x|)$ is a 
fixed non negative radially symmetric function in $\mathcal{D}(\R^3,\R)$, 
compactly supported in $B_1$, and 
 such that $\int \rho =1.$ Define $X_\eps := \rho_\eps * X.$  
We have
\begin{equation}\label{eq:cgv0}
T_{V_{t_1}}(X) - T_{V_{t_2}}(X) = T_{V_{t_1}}(X-X_\eps) - T_{V_{t_2}}(X-X_\eps) + T_{V_{t_1}}(X_\eps) - T_{V_{t_2}}(X_\eps).
\end{equation}
We first estimate, in view of \eqref{eq:weakvari},
\begin{equation}\label{eq:cgv1}\begin{split}
\big| T_{V_{t_1}}(X_\eps) - T_{V_{t_2}}(X_\eps) \big| &= \big| \int_{t_1}^{t_2} \iint 
D({\rm curl}(X_\eps))(x)\, : \, \xi\otimes\xi\: dV_t(x,\xi)\,dt\big|\\
&\leq 3 |t_2-t_1| \|D({\rm curl}(X_\eps))\|_\infty \Big(\sup_{t\in	I}\|V_t\|(A_\eps) \Big)\\
&\leq 3 |t_2-t_1| \frac{C_1}{\eps}\|{\rm curl}(X)\|_\infty \Big(\sup_{t\in
I}\|V_t\|(A_\eps)\Big),
\end{split}
\end{equation}
where $C_1:=\int|\nabla\rho|<+\infty$ is a fixed constant and $A_\eps := \left\{
{\rm dist}(x,{\rm supp}(X)) \leq \eps\right\}.$  
Next, for any $x\in \R^3$ and $j\in 1,2,3,$ we write 
$$
X_\eps^j(x)-X^j(x) = \int_{0}^\eps \eps^{-3} \zeta(\frac{r}{\eps}) \big( \int_{\partial B(x,r)} [X^j(y)-X^j(x)] 
d\mathcal{H}^2\big)\,dr. 
$$ 
For each $r>0,$ we expand
\begin{equation*}\begin{split}
\int_{\partial B(x,r)} [X^j(y)-X^j(x)]
d\mathcal{H}^2 &
= \int_{\partial B(x,r)}\int_0^1 \nabla X^j(sy+(1-s)x) \cdot (y-x) \, ds\, d\mathcal{H}^2\\
&= \int_0^1 \int_{\partial B(x,sr)} \nabla X^j(z) \cdot \frac{(z-x)}{rs}  d\mathcal{H}^2\frac{r}{s^2}\, ds\\
&= \int_0^1 \int_{B(x,sr)} \Delta X^j(z)\, dz \, \frac{r}{s^2}\, ds\\
&
= \int_{\R^3} \Delta X^j(z) k_{r}(|z-x|)\,dz,
\end{split}
\end{equation*}
where $k_r(\tau) = \int_{\tau/r}^{\max(\tau/r,1)} \frac{r}{s^2}\,ds= r(\frac{r}{\tau}-1)^+.$ It follows that
$$
X_\eps(x)-X(x) = K_\eps * \Delta X,
$$
where
$$
K_\eps(y) := \eps^{-3}\int_0^\eps\zeta(r/\eps)k_r(|y|)\,dr = \eps^{-1}\int_0^1\zeta(r)k_r(|y|/\eps)\,dr .
$$
Hence, for $i=1,2$ and summing over repeated indices, we obtain
\begin{equation*}\begin{split}
T_{V_{t_i}}(X_\eps-X) &= T_{V_{t_i}} ( K_\eps * \Delta X) = T_{V_{t_i}}\big(K_\eps * \big(\nabla {\rm div}(X) + {\rm curl}\,{\rm
curl}(X)\big)\big)\\
&= T_{V_{t_i}} \big( \nabla \big( K_\eps * {\rm div}(X)\big)\big) +
\eps_{jk\ell}\,T_{V_{t_i}}\big( \partial_jK_\eps * \big({\rm curl}(X)\cdot 
e_k\big)e_\ell\big)\\
&= \eps_{jk\ell}\,T_{V_{t_i}}\big( \partial_jK_\eps * \big({\rm curl}(X)\cdot 
e_k\big)e_\ell\big)
\end{split}
\end{equation*}
where we have used the fact that $T_{V_{t_i}}$ is boundary free. 
Hence
\begin{equation}\label{eq:cgv2}
\big| T_{V_{t_i}}(X-X_\eps) \big| 
 \leq 6 \Big(\sup_{t\in I}|\|V_t\|(A_\eps)\Big) \|DK_\eps\|_{1}\|{\rm
 curl}(X)\|_{\infty}.
\end{equation}
Inspection of $K_\eps$ yields the estimate
$\|DK_\eps\|_{1} \leq {C_2}\eps$, where $C_2>0$ depends only on $\rho$, and therefore, 
from \eqref{eq:cgv0},\eqref{eq:cgv1},\eqref{eq:cgv2} we
deduce
$$
\big| T_{V_{t_1}}(X)-T_{V_{t_2}}(X) \big| \leq \left( 3\frac{C_1}{\eps}|t_2-t_1| + 6C_2\eps \right)  \|{\rm curl}(X)\|_{\infty}
\Big(\sup_{t\in I}\|V_t\|(A_\eps)\Big). 
$$
The conclusion follows choosing $\eps:=|t_2-t_1|^\frac12$ and $C:=3C_1+6C_2.$\qed 

\medskip

In particular, we deduce :

\begin{cor}\label{cor:compact}
Let $(\gamma^n)_{n \in \N}$ be a sequence of smooth\footnote{They need only
satisfy the assumptions of Proposition \ref{lem:lrenpreserve}.} binormal curvature
flows for infinite curves, with initial data satisfying 
$$
\boL_* := \sup_{n \in \N} \boL_{ren}(\gamma^n_0) < +\infty.
$$
Then, up to a subsequence, there exists $(T_t)_{t \in \R} \in \boC(\R, Z_b)$ 
such that
$$
T[\gamma^n(t,\cdot)] \to T_t \text{ in } Z_b, \qquad\text{ as } n \to \infty,
$$
uniformly for $t$ in compact sets, where $b(R) := 2R + \max(\boL_*, 0).$ 
\end{cor}
\begin{proof}
Indeed, for such flows and for all $t \in \R$ we have
\begin{equation}\label{eq:bornereg}
\|T[\gamma^n(t,\cdot)]\|(B_R) \leq \|V[\gamma^n(t, \cdot)]\|(B_R) =
M(\gamma^n(t, \cdot), R) \leq 
\max(0, 2R + \boL_{ren} (\gamma^n)),
\end{equation}
where we have used \eqref{M-Rbound}. The conclusion then follows from
Proposition \ref{prop:Zcompact}, Proposition \ref{prop:estimee}, and
the Arzela-Ascoli theorem.
\end{proof}

\section{Global existence}\label{sect:existence}
In this section we present the proof of Theorem \ref{thm:existence}, for which
all necessary ingredients have now already been obtained.

We start by approximating the initial datum $\gamma_0$ by a sequence of smooth 
curves $\gamma^n_0$ such that
\begin{equation}
T[\gamma^n_0] \to T[\gamma_0] \quad\text{ and } \quad \boL_{ren}(\gamma^n_0) \to
\boL_{ren}(\gamma_0)
\end{equation}
as $n \to \infty$, and such that $\partial_{ss} \gamma^n_0$ is compactly support
(i.e. $\gamma^n_0$ is straight at both infinite ends) for all $n \in \N$. 
Such an approximation can easily be obtained by local convolution 
followed by rectification to a straight line sufficiently far away. 

In the sequel we denote by $\gamma^n$ the corresponding global classical 
solutions of \eqref{eq:main} with initial data $\gamma^n_0$. 
Let $(T_t)_{t \in \R}$ be the continuous family in $\boT$ obtained from 
Corollary \ref{cor:compact}. In particular
$$
T_0 = \lim_{n \to \infty} T[\gamma^n_0] = T[\gamma_0].
$$
Consider also the Radon measures 
$V_n(t)\,dt := V[\gamma^n(t,\cdot)]\,dt \in \boM(\R \times
\R^3 \times S^2).$ They satisfy (see \eqref{eq:bornereg})
\begin{equation}\label{eq:mes1}
V_n(t)\,dt\left( [a,b] \times B_R \times S^2 \right) \leq (b-a)
\max(0,2R + \boL_{ren}(\gamma_0^n)) , \qquad \forall R > 0,   
\end{equation}
for arbitrary $a < b \in \R.$ Up to a further subsequence, we may
therefore assume that $V_n(t)\, dt \rightharpoonup V_*$ in $\boM(\R \times
\R^3 \times S^2)$, and after disintegration and using \eqref{eq:mes1}
it follows that $V_* = V(t)\, dt$ where, for a.e. $t \in \R$, $V(t) \in \boM(
\R^3 \times S^2)$ satisfies
\[
\|V(t)\|(B_R) \leq \max(0,2R + \boL_{ren}(\gamma_0)) , \qquad \forall R > 0.   
\]
and in particular 
\[
\limsup_{R \to \infty }\|V(t)\|(B_R) - 2R \leq \boL_{ren}(\gamma_0).   
\]
The fact that $(V_t)_{t \in \R}$ is a generalized binormal flow in the sense of
Definition \ref{def:weakbf} follows easily from linearity and weak convergence
of measures, 
and the equality $T_t = T_{V_t}$ (i.e. $T_t$ is the first moment of $V_t$)
for a.e. $t \in \R$ also follows from the corresponding equalities at the level
of $\gamma^n$ and Corollary \ref{cor:compact} (see \cite{JeSm} for more details, 
which transpose in the present setting with no change).

\section{Weak strong uniqueness}\label{sect:weakstrong}

In this section we present the proof of Theorem \ref{thm:wsuniqueness}.

Let $J \subset \R$ be a compact interval such that $0 \in J.$ 
In this section, we consider a classical solution $\gamma \ :\ J \times \R \to \R^3$ of 
\eqref{eq:main} which satisfies that 
\begin{itemize}
\item $\boL_{ren}(\gamma(0,\cdot)) < +\infty,$
\item $\partial_{ss}\gamma \in \boC(J, H^2(\R))$,
\item $\forall\: t \in J$, $\gamma(t,\cdot)$ is without
self-intersection.
\end{itemize}
We then consider a weak solution in the sense of Definition \ref{def:weakbf},
$(T_t)_{t \in J}$ with associated $(V_t)_{t \in J}$, which agrees with $\gamma$ at
initial time, in the sense that 
\begin{equation}\label{eq:tempszero}
T_0 = T[\gamma(0,\cdot)] \quad \text{and}\quad V_0 = V[\gamma(0, \cdot)].
\end{equation}
Our goal is to prove that the equivalent of \eqref{eq:tempszero} remains true
for all $t \in J.$ For that purpose, we shall introduce an appropriate discrepancy
functional and eventually show that it satisfies a Gr\"onwall type inequality.

\medskip

For $t \in J$, we denote by $\Gamma_t$ the image of $\gamma(t,\cdot)$, 
$\tau_t : \Gamma_t \to \R^3$ its oriented unit tangent vector field.
From the no self-intersection assumption (and the finite renormalized
length to deal with infinity), it follows that there exists some  
security radius $r_s > 0$, uniform for $t \in J$,  such 
that each point $x$ in the tubular neighborhood of radius $r_s$ of $\Gamma_t$
possesses a unique closest point $P_t(x)$ on $\Gamma_t.$
We set
\begin{equation}\label{eq:defr}
r := \frac{1}{2}\min\left(r_s, \|\partial_{ss}\gamma\|_{L^\infty(J \times
\R)}^{-1}\right)  > 0,
\end{equation}
and define the vector field $X$ on $J \times \R^3$ by
\begin{equation}\label{eq:Xgamma}
X(x,t) = f(d^2(x,\Gamma_t)) \tau_t(P_t(x))
\end{equation}
where $d(\cdot, \Gamma_t)$ denotes the distance to $\Gamma_t$ and
$$
f(d^2) = \left\{
\begin{array}{ll}
\displaystyle \big(1- \big(\tfrac{d}{r}\big)^2\big)^3, & \ \text{for } \,0\:\leq d^2 \leq r^2,\\
\displaystyle \ 0, & \ \text{for } d^2\geq r^2.
\end{array}\right.
$$
Note that $f(d^2(\cdot,\Gamma_t))$ vanishes where $P_t$ is undefined, so that $X$ 
is globally well-defined. In addition, from the required regularity on $\gamma$ and the
expression for $f$ at the cut-off $d = r$, one deduces that $X$ has bounded continuous
derivatives up to order 2 for spatial directions, and up to order 1 for time.

By construction
\begin{equation}\label{eq:qualX}
|X| \leq 1 \quad \text{ and for } \xi \in S^2, \qquad  X(t,x) \cdot \xi = 1 \text{ iff } x \in \Gamma_t \text{
and } \xi = \tau_t(x).
\end{equation}
Note that $X$ is not compactly supported. 
In the sequel $\varphi : [0,\infty) \to [0,1]$ is a fixed smooth decreasing non-negative 
cut-off function being identically equal to $1$ on $[0,1]$ and with support in
$[0,2]$ and verifying $\|\varphi'\| \leq 2.$ 
For $R >0$, we let $\chi_R(x) := \varphi^2(|x|/R)$ be the corresponding radially
symmetric cut-off function on $\R^3$, and define the discrepancy function
\begin{equation}\label{eq:defKR}
\begin{split}
K_R(t) &= |V_t|(\chi_R) - \iint \left(X(t,x) \cdot \xi\right) \chi_R(x) \,
dV_t(x,\xi)\\
&=  \iint \left(1 - X(t,x) \cdot \xi\right) \chi_R(x) \,
dV_t(x,\xi).
\end{split}
\end{equation}
In view of \eqref{eq:qualX} the integrand in the second line of
\eqref{eq:defKR} is non negative, and we may define the
quantity\footnote{Possibly infinite at this stage.} 
\begin{equation}\label{eq:defK}
K(t) := \lim_{R \to \infty} K_R(t) = \sup_{R > 0} K_R(t).     
\end{equation}
\begin{lem}\label{lem:constancy}
Assume that $K(t)$ vanishes on $J$, then 
$$
T_t = T[\gamma(t,\cdot)] \quad \text{and}\quad V_t = V[\gamma(t, \cdot)]
$$
for all $t \in J.$
\end{lem}
\begin{proof}
If the quantity $K(t) = 0$ vanishes, then from its definition and
the non-negativity of the integrand it 
follows that $\|V_t\|(\R^3 \setminus \Gamma_t) =
0$. Therefore, since $\|T_t\| \leq \|V_t\|$ as measures, the geometric 
support of $T_t$ is necessarily included in $\Gamma_t$. 
The set $\Gamma_t$ is a one-dimensional $\boC^1$ submanifold of
$\R^3$ (in particular due to the non self-intersection assumption), 
without boundary. Since $T_t$ also has no boundary (in the sense of currents) 
by assumption, it follows from Federer constancy theorem 
(\cite{Fed} 4.1.31, see also \cite{Mor} 4.9) 
that $T_t = \alpha(t)T[\gamma(t,\cdot)]$ for some $\alpha(t) \in \R$.
The currents $T_t$ being in $\boT$, we may upgrade the former into
$\alpha(t) \in \Z.$ Besides, the map $t \mapsto T_t$ is continuous, and 
therefore, in view of the assumptions on $\gamma$, so is the map $t \mapsto 
\alpha(t) \in \Z$. Since $\alpha(0) = 1$ by assumption, it follows 
that $\alpha(t) = 1$ for all $t \in J$, and the
proof is hereby completed.
\end{proof}

For $t_* \in J$, by construction we have
\begin{equation}\label{eq:integree}
K_R(t_*) = K_R(0) + \|V_{t_*}\|(\chi_R) - \|V_{0}\|(\chi_R) - \int_0^{t_*}
\frac{d}{dt} \iint (X(t,x)\cdot \xi) \chi_R(x) \, dV_t(x,\xi)dt. 
\end{equation}
From \eqref{eq:weakvari}, or more precisely its immediate extension to time varying vector
fields with sufficient regularity, we have
\begin{equation}\label{eq:derivgr}
\frac{d}{dt} \iint (X(t,x)\cdot \xi) \chi_R(x) \, dV_t(x,\xi) = L_R(t) + C_{1,R}(t)
+ C_{2,R}(t), 
\end{equation}
where
\begin{align*}
&L_R(t) := \iint \left[\partial_t X \cdot \xi - D({\rm curl} X)\, : \, (\xi \otimes
\xi)\right] \chi_R \, dV_t,\\ 
&C_{1,R}(t) := -\iint \sum_{i,j} \big[({\rm curl} X)_j \partial_i \chi_R -
(\nabla \chi_R \times \partial_i X)_j \big]\xi_i\xi_j dV_t,\\
&C_{2,R}(t) := -\iint \sum_{i,j} (\partial_i \nabla \chi_R \times X)_j \xi_i\xi_j
dV_t.
\end{align*}

The term $L_R(t)$ (without the corresponding cut-off $\chi_R$) 
was already treated in the analysis \cite{JeSm} of finite mass flows. 
The terms $C_{1,R}(t)$ and $C_{2,R}(t)$ arise only due
to the spatial cut-off, their integrands are supported ($x$-wise) only in the region $R \leq
|x| \leq 2R,$ and they are respectively first and second order in the cut-off
derivatives. 

\medskip

Regarding $L_R(t)$, we first recall from \cite{JeSm} Proposition 4 the following key 
estimate. It was stated in \cite{JeSm} in the context of a reference solution
$\gamma : J \times \mathbb{T}^1 \to \R^3$ for the binormal curvature flow 
for closed curves, but the proof carries word for word to the case of unbounded 
curves extending to infinity because the estimate is {\it pointwise}.

\begin{prop}\label{prop:core}
For any $\xi\in S^2$, 
the estimate 
\begin{equation}\label{eq:waou}
\bigl|\partial_t X \cdot \xi - D({\rm curl} X) : (\xi \otimes \xi)  \bigr|
\leq  C \left( 1 -
X \cdot \xi\right)
\end{equation}
holds on $J \times \R^3,$ where 
$
C := \frac{54}{r^2} + 14 \|\partial_{sss}\gamma\|_{L^\infty(J\times \R)}.
$
\end{prop}

As a consequence, for $t \in J$
\begin{equation}\label{eq:borneI1}
L_R(t) \leq C K_R(t).
\end{equation}

It therefore only remains to analyse the cut-off contributions $C_{1,R}(t)$ and
$C_{2,R}(t).$ 

We begin with $C_{2,R}(t)$ which is straightforward due to the second derivative
with respect to the cut-off. Indeed,
\begin{equation*}\begin{split}
|C_{2,R}(t)| &
\leq \sqrt{3} \sup_{i,j} \|\partial_{i,j}\chi_R\|_\infty
\|X\|_\infty \|V_t\|(B_{2R} \setminus B_{R})\\
& \leq \frac{\sqrt{3}}{R^2}\sup_{i,j}  \|\partial_{i,j}\chi_1\|_\infty
\|V_t\|(B_{2R}).
\end{split}\end{equation*}
As a consequence, 
\begin{equation}\label{eq:borneC2}
\limsup_{ R \to \infty} \sup_{t \in J} |C_{2,R}(t)| \lesssim \limsup_{ R \to
\infty} \sup_{t \in J} \frac{\|V_t\|(B_{2R})}{R^2} \leq \limsup_{ R \to
\infty} \sup_{t \in J} \frac{\boL_{ren}(\gamma(0,\cdot)) + 2R}{R^2} = 0.
\end{equation}

In order to estimate $C_{1,R}(t)$, which involves first derivatives of $X$, we
define implicitly, for $t \in J$ and for $x$ in the support of $X(\cdot,t)$, 
the function $\zeta$ through the identity
$$
P_t(x) = \gamma(t, \zeta(t,x)),
$$
i.e. $\zeta(t,x)$ is the (unique) arc-length parameter $s$ of the closest projection of
$x$ onto $\Gamma_t$. In particular, 
\begin{equation}\label{eq:orthoproj}
(x - \gamma(t,\zeta(t,x)) \cdot \partial_s\gamma(t,\zeta(t,x)) \equiv 0.
\end{equation}
By the chain rule and the definition of $X$, 
$$
\partial_i X = 2df'(d^2)\partial_i d\, \partial_s\gamma(\zeta) +
f(d^2)\partial_{ss}\gamma(\zeta)\partial_i \zeta. 
$$
To estimate the term $\partial_i \zeta$ we differentiate \eqref{eq:orthoproj}, 
$$
\partial_s \gamma^i(\zeta) - \partial_i\zeta + (x - \gamma(\zeta)) \cdot
\partial_{ss}\gamma(\zeta) \partial_i \zeta = 0, 
$$
so that
$$
|\partial_i \zeta| = \left|\frac{\partial_s\gamma^i(\zeta)}{1 - (x-\gamma(\zeta))
\cdot \partial_{ss}\gamma(\zeta)}\right| \leq 2,
$$
where we have made use of \eqref{eq:defr} for the last inequality. 
Therefore,
\begin{equation}\label{eq:bornedX}
\sup_i |\partial_i X | \leq \frac{6}{r^2} d + 2 |\partial_{ss}\gamma(\zeta)|.
\end{equation}
Since $d(x,t) = |x-\gamma(t, \zeta(t,x))|$ 

Using that $|\varphi'|\leq 2$, the integrand of $C_{1,R}(t)$ is first bounded as 
$$
|\sum_{i,j} \big[({\rm curl} X)_j \partial_i \chi_R -
(\nabla \chi_R \times \partial_i X)_j \big]\xi_i\xi_j| \leq \frac{48}{R}
\sup_i |\partial_i X| \varphi(|x|/R). 
$$
Together with \eqref{eq:bornedX}, this yields
\begin{align*}
|C_{1,R}(t)| &\leq \frac{288}{r^2} \iint
\frac{d}{R}\varphi(|x|/R) 1_{d \leq r} \, dV_t + \frac{96}{R} \|V_t\|(B_{2R} \setminus B_{R}) 
\sup_{\substack{|x| \geq R\\ d \leq r}}|\partial_{ss}\gamma(t,\zeta(t,x))|\\
&:= C_{11,R}(t) + C_{12,R}(t).
\end{align*}
We begin with $C_{12,R}(t).$ By assumption on $V_t$ we have   
$$
\limsup_{R \to \infty} \sup_{t \in J}\frac{\|V_t\|(B_{2R})}{R} \leq \lim_{R
\to \infty} \frac{\boL_{ren}(\gamma(0,\cdot)) + 2R}{R} = 2.
$$
Since $\partial_{ss}\gamma \in
\boC(J,H^2(\R))$ by assumption, we also have
$$
\lim_{R \to \infty} \sup_{t \in J} \sup_{\substack{|x| \geq R\\ d \leq
r}}|\partial_{ss}\gamma(t,\zeta(t,x))| = 0,
$$
and therefore,
\begin{equation*}
\lim_{R \to \infty} \sup_{t \in J} |C_{12,R}(t)| = 0.
\end{equation*}
To estimate $C_{11,R}(t)$, we first write
$$
\iint
\frac{d}{R}\varphi(|x|/R) 1_{d \leq r} \, dV_t \leq \frac12 \iint ( d^2 \chi_R
1_{d \leq r} +
\frac{1_{|x| \leq 2R}}{R^2}) \, dV_t =: C_{111,R}(t) + C_{112,R}(t). 
$$
As with $C_{2,R}$ above,  we obtain 
\begin{equation*}
\lim_{R \to \infty} \sup_{t \in J} |C_{112,R}(t)| = 0.
\end{equation*}
It thus only remains to control $C_{111,R}(t).$ Here, we use the fact that
from the definition of $X$ and the expression for $f$, 
$$
(1 - X \cdot \xi) \geq \frac12 \frac{d^2}{r^2} 1_{d \leq r} \qquad \forall \xi
\in S^2. 
$$
Hence,
$$
|C_{111,R}(t)| \leq \iint (1 - X \cdot \xi) \chi_R \, dV_t = K_R(t).
$$
We may now come back to \eqref{eq:integree}, gather our estimates and then take
the limsup as $R \to \infty.$ Since  
$$
\limsup_{R \to \infty} \|V_{t_*}\|(\chi_R) - \|V_0\|(\chi_R) \leq 0
$$
(this follows e.g. by the layer cake formula and the assumptions on $(V_t)_{t
\in J}$ in the definition \eqref{def:weakbf} of a weak solution), this yields
$$
K(t_*) \leq K(0) + (C+288)\int_0^{t_*} K(t)\, dt.
$$
Since $K(0) = 0$, from Gr\"onwall inequality we finally infer that $K$
identically vanishes on $J$ and therefore the weak-strong uniqueness result follows from
Lemma \ref{lem:constancy}.

\medskip

\noindent{\bf{Acknowledgments:}} The authors acknowledge the funding from the
European Research Council (ERC) under the European Union's Horizon 2020
research and innovation programme (Grant agreement 101097172 -- GEOEDP), the
French ANR project BOURGEONS, the Laboratoire Jacques-Louis Lions, and
the Natural Sciences and Engineering Research Council of Canada under Operating Grant 261955. \par 

\medskip

\noindent{\bf{AI disclosure:}} No artificial intelligence was used for any
purpose for this work.

\medskip

\noindent {\bf Addresses:}

\noindent
{Valeria Banica}: {Laboratoire Jacques-Louis Lions, Sorbonne Universit\'e, 4
place Jussieu BC 187, 75252 Paris Cedex 05, France.  E-mail:
valeria.banica@sorbonne-universite.fr}

\smallskip

\noindent
{Robert L. Jerrard}: {University of Toronto, Department of Mathematics,
Toronto, Ontario, M5S 2E4, Canada. E-mail: rjerrard@math.toronto.edu}

\smallskip

\noindent
{Didier Smets}: {Laboratoire Jacques-Louis Lions, Sorbonne Universit\'e, 4
place Jussieu BC 187, 75252 Paris Cedex 05, France.  E-mail:
didier.smets@sorbonne-universite.fr}

\vspace{1in}

\end{document}